\documentclass[11pt,a4paper]{article}
\usepackage[T1]{fontenc}
\usepackage[utf8]{inputenc}
\usepackage{mathpazo}
\usepackage{courier}
\usepackage{xcolor}
\usepackage[margin=2.5cm]{geometry}
\usepackage{amsmath,amssymb,amsthm}
\usepackage{graphicx}
\usepackage{booktabs}
\usepackage{threeparttable}
\usepackage{caption}
\usepackage{setspace}
\usepackage[round,authoryear]{natbib}
\usepackage[colorlinks=true,linkcolor=blue!50!black,citecolor=blue!50!black,urlcolor=blue!50!black]{hyperref}
\newtheorem{proposition}{Proposition}
\newtheorem{remark}{Remark}
\newcommand{\E}{\mathbb{E}}

\title{\textbf{Public debt and growth in Senegal: threshold econometrics and an optimal debt ceiling from stochastic singular control}}
\author{Madiop Gueye\thanks{Laboratoire de Recherches en Economie de Saint Louis (LARES), Universit\'e Gaston Berger, Saint-Louis. E-mail:  madiop.gueye@ansd.sn}
\and Cheikh Tidiane Ndiaye\thanks{Laboratoire de Recherches en Economie de Saint Louis (LARES), Universit\'e Gaston Berger, Saint-Louis.}
\and Babacar Mbaye Ndiaye\thanks{Laboratory of Mathematics of Decision and Numerical Analysis. Cheikh Anta Diop University, Dakar, Senegal.}}
\date{December 2026}

\begin{document}
\maketitle

\begin{abstract}
\noindent Senegal's public debt reached 118.4\% of GDP in 2024, far above the 70\% ceiling of the WAEMU convergence framework. We ask what debt ceiling Senegal should target, and we answer in two steps. First, we re-examine the empirical claim that growth turns negative beyond a debt threshold of about 63\%. 
Using real GDP growth, lagged debt to mitigate simultaneity, Luukkonen--Saikkonen--Ter\"asvirta linearity tests, logistic smooth transition (LSTR) models, Hansen threshold regressions, and bootstrap inference robust to unidentified thresholds under the null, we find no statistically significant debt threshold in the 1981--2024 data.
 Across six specifications, bootstrap $p$-values range from 0.29 to 0.97, and the 95\% confidence set for the threshold spans most of the observed debt distribution.
 Second, since the growth--debt nexus cannot pin down a threshold, we derive the ceiling from a decision problem. The debt ratio follows a controlled geometric diffusion; the government trades off the convex cost of carrying debt against the cost of fiscal consolidation. The resulting singular stochastic control problem has an explicit free-boundary solution: it is optimal to keep debt below a ceiling $b^*$ and to consolidate only when the ceiling is reached. Under a baseline calibration for Senegal, $b^*\approx 59\%$ of GDP; propagating parameter uncertainty yields a median of 49\% and a 90\% band of 21--122\%, with a 74\% probability that the optimal ceiling lies below the WAEMU norm. With consolidation capped at 3\% of GDP per year, the optimal trigger is 48\% and the median time needed to bring debt back below 70\% is about seven years. Finally, we confront the cost parameters with BCEAO fiscal tables. The interest bill cannot identify how borrowing costs respond to debt, but the government's fiscal reaction (0.05 points of primary balance per point of debt) reveals a cost ratio consistent with the calibration. Read through the full model, it implies a ceiling of 22\% (90\% interval 20--57\%). Past fiscal effort also weakens above about 47\% of GDP (significant on 1981--2018).


\end{abstract}


\section{Introduction}
Senegal's public debt ratio has risen almost continuously since the post-HIPC/MDRI low of 14\% of GDP in 2006. It crossed the WAEMU convergence ceiling of 70\% in 2020, reached 99\% in 2023 and 118.4\% in 2024 in the data used here (BCEAO). The increase, together with the upward revision of past fiscal data after the recent audit of public finances, has revived two questions: whether the regional 70\% norm is relevant for Senegal, and what level of debt the country should aim for.

A common empirical answer, following \citet{ReinhartRogoff2010}, looks for a \emph{growth threshold}: the debt level above which additional debt lowers growth. 

In single-country studies that incorporate thresholds, the dependent variable may be nominal growth, which can include implausible observations. Debt may be introduced in contemporaneous form, and the denominator—GDP—thereby creates a mechanical link to growth. A linearity test might compare linear coefficients with non-linear ones, rather than testing whether the non-linear component is zero. More importantly, the threshold and slope parameters may not be statistically identifiable (in terms of standard errors). This is known as the "Davies problem": a nuisance parameter that exists only under the alternative hypothesis \citep{Davies1987,Hansen1996}.

This paper makes two contributions. The first is a careful re-estimation. We use real GDP growth and lagged debt, run Luukkonen--Saikkonen--Ter\"asvirta (LST) linearity tests with the \citet{Terasvirta1994} specification sequence, estimate a parsimonious LSTR model and a \citet{Hansen2000} threshold model, and conduct inference by bootstrap. The results are unambiguous: once inference accounts for the threshold being estimated, there is no significant debt threshold in Senegal's 1981--2024 data. The apparently strong regime coefficients obtained at a fixed threshold (Wald $p\approx 10^{-6}$) disappear under Davies-robust bootstrap tests ($p=0.39$--$0.41$). The 95\% confidence set for the threshold spans roughly 32--72\% of GDP. This is consistent with the cross-country literature, which finds that common thresholds are fragile once heterogeneity and endogeneity are addressed \citep{EberhardtPresbitero2015,Chudik2017,Herndon2014}.

The second contribution is conceptual and quantitative. An optimal debt level is a policy choice under uncertainty, not a regression coefficient. We therefore derive the ceiling from a stochastic control problem in the tradition of \citet{CadenillasHuaman2016}, \citet{Ferrari2018} and \citet{Callegaro2020}. The debt-to-GDP ratio evolves as a controlled diffusion whose drift is the interest--growth differential and whose volatility reflects growth, exchange-rate and fiscal shocks. The government minimises the expected discounted sum of (i) a convex cost of carrying debt and (ii) a proportional cost of fiscal consolidation. The problem is one of \emph{singular} stochastic control \citep{HarrisonTaksar1983,KaratzasShreve1984}. Its solution is a reflecting barrier, the optimal debt ceiling $b^*$, characterised by a free-boundary problem for the Hamilton--Jacobi--Bellman (HJB) variational inequality. We give a closed-form expression for $b^*$ when the drift is constant, a verification argument, and a monotone finite-difference/policy-iteration scheme for state-dependent drifts. The scheme lets the econometric growth--debt relation feed directly into the debt dynamics. We also solve a bounded-rate version in which consolidation cannot exceed a given share of GDP per year, which is closer to fiscal practice.

The baseline optimal ceiling is 59\% of GDP. It rises with the cost of consolidation (the fiscal multiplier), with volatility (the option value of waiting) and with the discount rate. It falls with the real interest rate, with the sensitivity of risk premia to debt, and with the primary deficit. Propagating parameter uncertainty gives a median of 49\% and a 90\% band of 21--122\%. The WAEMU norm of 70\% thus sits in the upper part of the distribution, and Senegal's 2024 level lies above the ceiling in 94\% of draws. Estimating the cost parameters from BCEAO fiscal tables supports this conclusion. The fiscal reaction function reveals a cost ratio that, read through the full model, places the ceiling at or below the baseline (22\%, 90\% interval 20--57\%). It also shows that past fiscal effort weakened above about 47\% of GDP. The policy implication is not a precise number but a range, together with an adjustment rule: keep debt below roughly 50--60\% of GDP, and, starting from 118\%, consolidate at the maximum politically feasible pace until debt falls below the trigger.

The article is organized as follows. Section~\ref{sec:lit} reviews the literature. Section~\ref{sec:data} presents the data and corrections. Section~\ref{sec:econ} contains the econometric analysis. Section~\ref{sec:model} develops the stochastic control model, and Section~\ref{sec:results} its calibration and results. Section~\ref{sec:estim} estimates the cost of debt from BCEAO fiscal data.  Finally, in Section~\ref{sec:concl}, we present conclusions and  policy implications. 

\section{Related literature}\label{sec:lit}
\paragraph{Debt and growth.} The debt-overhang view \citep{Krugman1988,Sachs1989} predicts a non-linear, eventually negative effect of debt on growth, and early panel work on external debt found such a pattern \citep{Pattillo2002}. \citet{ReinhartRogoff2010} popularised a 90\% threshold for public debt, but \citet{Herndon2014} showed that the result depended on data errors and weighting choices. Subsequent studies report negative average effects \citep{KumarWoo2010,Cecchetti2011,CheckeritaRother2012} but little evidence of a common threshold once cross-country heterogeneity, dynamics and reverse causality are handled \citep{EberhardtPresbitero2015,Chudik2017}. For a single country with fewer than fifty annual observations, the statistical challenge is sharper still, and threshold inference must confront the Davies problem.

\paragraph{Smooth transition and threshold models.} STR models \citep{Terasvirta1994,vanDijk2002} let the effect of a regressor change smoothly with a transition variable. Linearity is tested with LM tests based on a Taylor expansion of the transition function \citep{Luukkonen1988}, which circumvents the unidentified parameters under the null. Discrete threshold models are estimated by concentrated least squares \citep{Hansen2000}. Their existence is tested with bootstrap sup-$F$ statistics \citep{Hansen1996}, and the threshold's confidence set is obtained by inverting a likelihood-ratio statistic whose asymptotic distribution is non-standard.

\paragraph{Stochastic control of public debt.} \citet{CadenillasHuaman2016} model the debt ratio as a controlled diffusion and derive an explicit optimal debt ceiling. \citet{CadenillasHuaman2018} study the cost of failing to reach it. \citet{Ferrari2018} formulates debt reduction as a singular control problem and characterises the ceiling through an associated optimal stopping problem. \citet{Callegaro2020} add partial observation of growth, and \citet{FerrariRodosthenous2020} add regime-switching growth. To the best of our knowledge, this literature has not been combined with country-level threshold econometrics, nor calibrated for a WAEMU economy. Such a combination is useful precisely because, as we show, the econometric threshold is not identified, while the control-theoretic ceiling is well defined and its sensitivity can be quantified.

\section{Data and stylised facts}\label{sec:data}
The dataset covers 1980--2024 (45 annual observations): the debt-to-GDP ratio (BCEAO; variable \texttt{encpib}), the investment rate, debt service as a percentage of exports, trade openness and population growth. We made three corrections.

\begin{enumerate}
\item \emph{Growth.} The growth series of the original study (\texttt{tx\_croiss}) coincides exactly from 2000 onwards with \emph{nominal} GDP growth in local currency from the World Development Indicators (WDI). Before 2000 it contains implausible values: 44.95\% in 1990, when nominal GDP actually fell by 0.9\%, and 26.0\% in 1982 against 18.5\% in the WDI. Nominal growth also conflates real activity with the 1994 CFA franc devaluation (34\% nominal growth, but $-0.05\%$ real growth). Our dependent variable is therefore \emph{real} GDP growth (WDI series NY.GDP.MKTP.KD.ZG). The original series is used only in robustness checks.
\item \emph{Openness.} The 2014 and 2015 values (14.2\% and 14.9\%) are recording errors; the WDI trade-to-GDP ratio is about 58\%. We replace these two values with WDI figures. As a robustness check, we use the WDI openness series throughout.
\item \emph{Timing.} Debt enters the regressions with a one-year lag, $d_{t-1}$, both as a regressor and as the transition variable. This removes the mechanical link through the GDP denominator and mitigates reverse causality.
\end{enumerate}

\begin{figure}[h!]
\centering
\includegraphics[width=\textwidth]{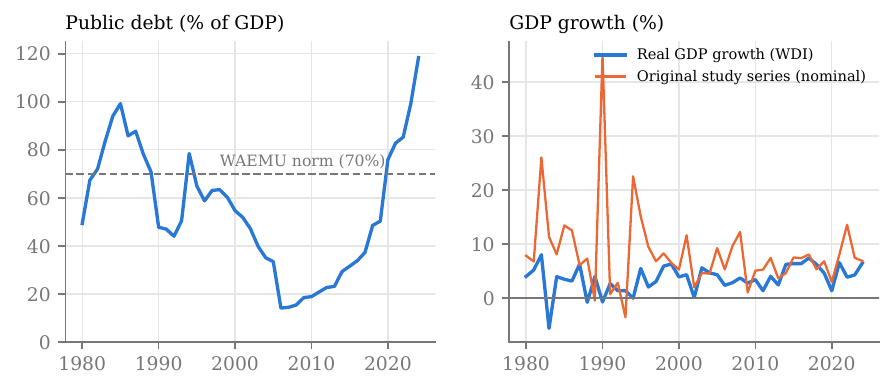}
\caption{Public debt and GDP growth in Senegal, 1980--2024. Left: debt ratio (BCEAO) and the WAEMU 70\% norm. Right: real GDP growth (WDI) against the growth series of the original study, which is nominal and contains outliers (e.g.\ 1990).}
\label{fig:data}
\end{figure}

Figure~\ref{fig:data} shows three debt cycles: the build-up of the 1980s (peak 99\% in 1985), the decline under HIPC and MDRI relief (14\% in 2006), and the rapid increase since 2012, which accelerated after 2019. Real growth averaged 3.6\% (s.d.\ 2.6), with no visible co-movement with debt; their unconditional correlation is $-0.00$. Descriptive statistics and unit-root tests are in Table~\ref{tab:desc}. Real growth is stationary. For the debt ratio, the ADF test does not reject a unit root while the KPSS test does not reject stationarity, a typical low-power outcome with $T=45$. A ratio to GDP cannot be integrated in the long run, and the residuals of all regressions below are clearly stationary (ADF $=-6.56$), so the regressions are balanced.

\begin{table}[t]
\centering
\begin{threeparttable}
\caption{Descriptive statistics and unit-root tests, 1980--2024}\label{tab:desc}
\small
\begin{tabular}{lrrrrrrr}
\toprule
 & Mean & S.d. & Min & Max & ADF ($p$) & KPSS ($p$) & ZA ($p$) \\
\midrule
Real GDP growth (\%) & 3.64 & 2.58 & $-5.65$ & 8.01 & 0.004 & 0.044 & 0.021 \\
Original growth series (\%) & 8.39 & 7.65 & $-3.60$ & 44.95 & 0.228 & 0.035 & 0.000 \\
Debt / GDP (\%) & 54.89 & 26.42 & 14.14 & 118.39 & 0.949 & $>0.10$ & 0.999 \\
Investment / GDP (\%) & 23.02 & 8.07 & 10.47 & 45.31 & 0.491 & 0.010 & 0.909 \\
Debt service / exports (\%) & 20.93 & 15.78 & 4.28 & 65.63 & 0.768 & $>0.10$ & 0.981 \\
Openness (\%, corrected) & 45.98 & 10.18 & 25.62 & 64.12 & 0.259 & $>0.10$ & 0.556 \\
Population growth (\%) & 2.70 & 0.19 & 2.32 & 3.03 & 0.385 & $>0.10$ & 0.421 \\
\bottomrule
\end{tabular}
\begin{tablenotes}\footnotesize
\item ADF: augmented Dickey--Fuller with constant, lag chosen by AIC ($H_0$: unit root). KPSS: $H_0$ level stationarity. ZA: Zivot--Andrews with a break in the intercept ($H_0$: unit root without break). All variables are stationary in first differences at the 1\% level, except debt service (10\%).
\end{tablenotes}
\end{threeparttable}
\end{table}

\section{Is there a debt threshold? Econometric evidence}\label{sec:econ}
\subsection{Specification}
The linear benchmark is
\begin{equation}\label{eq:lin}
g_t = \beta_0 + \beta_d\, d_{t-1} + \beta_1\, inv_t + \beta_2\, open_t + \beta_3\, pop_t + \beta_4\, g_{t-1} + \varepsilon_t ,
\end{equation}
where $g_t$ is real growth and $d_{t-1}$ is the lagged debt ratio. The non-linear alternative is a logistic smooth transition regression (LSTR1) in which the intercept and the debt coefficient switch regime with lagged debt:
\begin{equation}\label{eq:lstr}
g_t = \mathbf{x}_t'\boldsymbol\beta + (\theta_0 + \theta_1 d_{t-1})\, G(d_{t-1};\gamma,c) + \varepsilon_t, \qquad
G(s;\gamma,c) = \Big[1+\exp\Big(-\tfrac{\gamma}{\hat\sigma_s}(s-c)\Big)\Big]^{-1}.
\end{equation}
The effect of debt is $\beta_d$ in the lower regime ($G=0$) and $\beta_d+\theta_1$ in the upper regime ($G=1$). The regime \emph{sum}, not $\theta_1$ alone, is the upper-regime effect; this point was misread in the original study. Scaling $\gamma$ by the standard deviation of $s$ makes it unit-free \citep{Terasvirta1994}. Letting only the debt-related terms switch keeps the model parsimonious. The original specification had 15 parameters for 44 observations. As $\gamma\to\infty$, \eqref{eq:lstr} becomes the threshold model of \citet{Hansen2000}:
\begin{equation}\label{eq:tar}
g_t = \mathbf{x}_t'\boldsymbol\beta + (\delta + \theta_1 d_{t-1})\,\mathbf 1\{d_{t-1}>c\} + \varepsilon_t .
\end{equation}

\subsection{Linearity tests}
Under $H_0:\theta_0=\theta_1=0$, the parameters $(\gamma,c)$ are unidentified, so standard Wald tests of the non-linear block are invalid \citep{Davies1987}. The test used in the original paper, which set the linear and non-linear coefficients equal, does not test linearity at all. Following \citet{Luukkonen1988}, we replace $G$ by a third-order Taylor expansion around $\gamma=0$ and test the auxiliary regression terms with $F$ statistics. We use two variants: all regressors interact with powers of $d_{t-1}$, and only the switching terms of \eqref{eq:lstr} do. The Ter\"asvirta sequence $H_{04}, H_{03}, H_{02}$ is used to choose between LSTR1 and LSTR2.

\begin{table}[t]
\centering
\begin{threeparttable}
\caption{LST linearity tests (transition variable $d_{t-1}$)}\label{tab:lm}
\small
\begin{tabular}{lcccccc}
\toprule
 & \multicolumn{3}{c}{All regressors switch} & \multicolumn{3}{c}{Intercept and debt switch} \\
\cmidrule(lr){2-4}\cmidrule(lr){5-7}
Hypothesis & $F$ & df & $p$ & $F$ & df & $p$ \\
\midrule
$H_0$: linearity (LM3) & 1.217 & (14, 24) & 0.326 & 1.859 & (3, 35) & 0.155 \\
$H_{04}$: $\beta_3=0$ & 1.144 & (4, 24) & 0.360 & 2.343 & (1, 35) & 0.135 \\
$H_{03}$: $\beta_2=0\mid\beta_3=0$ & 0.966 & (5, 28) & 0.455 & 2.565 & (1, 36) & 0.118 \\
$H_{02}$: $\beta_1=0\mid\beta_2=\beta_3=0$ & 1.483 & (5, 33) & 0.222 & 0.531 & (1, 37) & 0.471 \\
\bottomrule
\end{tabular}
\begin{tablenotes}\footnotesize
\item $F$-versions of the LM tests of \citet{Luukkonen1988} and the sequence of \citet{Terasvirta1994}; $T=44$ (1981--2024). In the restricted variant the auxiliary terms are $s^2,s^3,s^4$ with $s=d_{t-1}/\hat\sigma_d$.
\end{tablenotes}
\end{threeparttable}
\end{table}

Linearity is not rejected at conventional levels in either variant (Table~\ref{tab:lm}). Following the modelling cycle strictly, one would stop here. We nevertheless estimate the non-linear models, both to measure how much the data can say about $c$ and to compare with the earlier estimate.

\subsection{LSTR and threshold estimates}
Model \eqref{eq:lstr} is estimated by concentrated non-linear least squares. We use a grid of 141 values of $c$ between the 15th and 85th percentiles of $d_{t-1}$ and 60 values of $\gamma\in[0.5,200]$ on a logarithmic scale, followed by Levenberg--Marquardt refinement. Model \eqref{eq:tar} is estimated by minimising the sum of squared residuals over all admissible sample values of $c$, with 15\% trimming.

\begin{table}[t]
\centering
\begin{threeparttable}
\caption{Linear, LSTR and threshold estimates (dependent variable: real GDP growth)}\label{tab:est}
\small
\begin{tabular}{lccc}
\toprule
 & Linear \eqref{eq:lin} & LSTR \eqref{eq:lstr} & TAR \eqref{eq:tar} \\
\midrule
Constant & 6.329 (4.084) & 19.496 (5.622) & 19.605 (5.647) \\
$d_{t-1}$ (lower regime) & 0.003 (0.012) & 0.027 (0.022) & 0.025 (0.021) \\
Investment rate & 0.076 (0.050) & 0.108 (0.048) & 0.111 (0.048) \\
Openness & 0.061 (0.040) & 0.043 (0.040) & 0.041 (0.039) \\
Population growth & $-2.541$ (1.607) & $-7.507$ (1.928) & $-7.507$ (1.932) \\
$g_{t-1}$ & $-0.154$ (0.156) & $-0.142$ (0.129) & $-0.142$ (0.130) \\
$\theta_0$ / $\delta$ (intercept shift) & --- & $-9.422$ (2.646) & $-9.545$ (2.668) \\
$\theta_1$ (debt $\times$ regime) & --- & 0.103 (0.043) & 0.106 (0.043) \\
\midrule
Upper-regime debt effect $\beta_d+\theta_1$ & --- & 0.130 (0.028) & 0.131 (0.029) \\
Threshold $\hat c$ (\% of GDP) & --- & 49.6 & 49.3 \\
Slope $\hat\gamma$ & --- & 200 (upper bound) & $\infty$ \\
$R^2$ / adj.\ $R^2$ & 0.136 / 0.022 & 0.310 / 0.176 & 0.311 / 0.178 \\
\midrule
Wald test $\theta_0=\theta_1=0$, $c$ \emph{taken as known} & --- & $p=1.8\times10^{-6}$ & --- \\
Bootstrap LR test of linearity & --- & $p=0.409$ & --- \\
Hansen bootstrap sup-$F$ test & --- & --- & $F=11.20$, $p=0.394$ \\
\bottomrule
\end{tabular}
\begin{tablenotes}\footnotesize
\item Newey--West (HAC, 2 lags) standard errors in parentheses; for LSTR and TAR they are conditional on $(\hat\gamma,\hat c)$ and therefore overstate precision. Linear model: $F$-test of joint significance $p=0.33$; Breusch--Godfrey (2) $p=0.36$. Bootstrap tests: 499 (LSTR) and 1{,}999 (TAR) wild (Rademacher) replications under the linear null.
\end{tablenotes}
\end{threeparttable}
\end{table}

Table~\ref{tab:est} contains the central lesson of the econometric part. In the linear model, lagged debt has no effect on growth: the coefficient is $0.003$, with a 95\% interval of $[-0.021, 0.027]$, meaning that 10 additional points of debt change growth by between $-0.2$ and $+0.3$ points. The LSTR estimate converges to an abrupt transition ($\hat\gamma$ at the grid bound) with $\hat c\approx 49.6\%$. \emph{Conditional} on this threshold, the regime terms look highly significant (Wald $p\approx 2\times10^{-6}$). This conditional inference is precisely what is invalid: $c$ was chosen to maximise the fit. The Davies-robust bootstrap LR test, which re-estimates $(\gamma,c)$ in each replication, gives $p=0.41$. Hansen's sup-$F$ test gives $p=0.39$ with a fixed-regressor (heteroskedasticity-robust) bootstrap, and $p=0.18$ with a homoskedastic one.

The estimated pattern is also economically implausible as a debt mechanism. Crossing $\hat c$ is associated with a drop in growth of $\theta_0+\theta_1\hat c\approx -4.3$ points, which then \emph{shrinks} as debt rises further and vanishes at about 92\% of GDP. The upper regime consists of 1982--1990, 1994--2002 and 2020--2024: the structural-adjustment years, the devaluation and its aftermath, and the COVID-19 shock with the post-2020 debt surge. The ``threshold'' therefore separates crisis episodes from other years; it does not identify a level of debt beyond which debt itself becomes harmful.

\begin{figure}[h!]
\centering
\includegraphics[width=\textwidth]{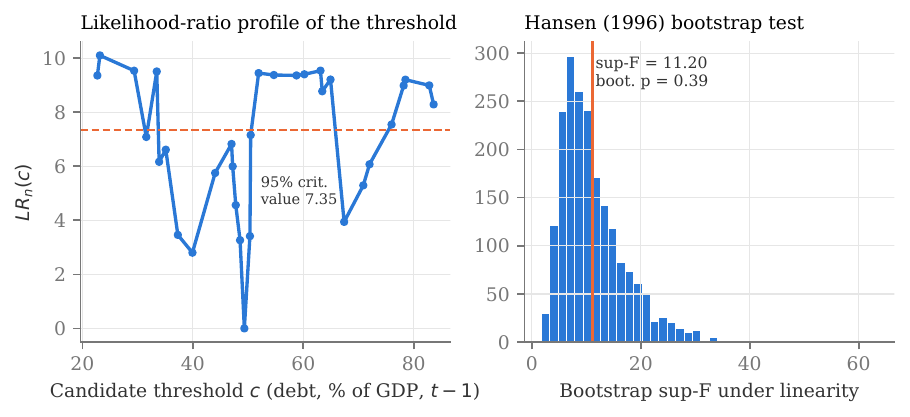}
\caption{Left: likelihood-ratio profile $LR_n(c)=T\,[S_T(c)-S_T(\hat c)]/S_T(\hat c)$ of the threshold model; the 95\% confidence set $\{c: LR_n(c)\le 7.35\}$ \citep{Hansen2000} is the union of intervals where the curve lies below the dashed line. Right: bootstrap distribution of the sup-$F$ statistic under linearity (1{,}999 fixed-regressor replications).}
\label{fig:tar}
\end{figure}

\subsection{Bootstrap inference on the threshold}
\begin{figure}[h!]
\centering
\includegraphics[width=0.5\textwidth]{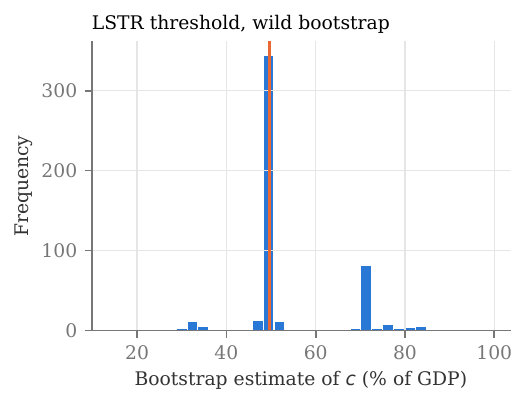}
\caption{Wild bootstrap distribution (499 replications) of the LSTR threshold estimate $\hat c$; vertical line: point estimate.}
\label{fig:lstrboot}
\end{figure}

Figure~\ref{fig:tar} shows the LR profile of the threshold model. The 95\% confidence set, obtained by inverting the LR statistic with Hansen's critical value $-2\ln(1-\sqrt{0.95})=7.35$, is $\{31.6\}\cup[33.9,\,50.5]\cup[67.4,\,72.0]$. It is disconnected, contains the WAEMU norm, and covers most of the range between 32\% and 72\% of GDP. The wild bootstrap distribution of the LSTR estimator $\hat c$ (Figure~\ref{fig:lstrboot}) piles up at the few sample points where the fit jumps, around 49\% and 70\%, and has a 90\% percentile interval of $[47.9,\,71.2]$. Neither distribution supports a precise threshold, and neither supports 63.1\%.

\subsection{Robustness}
Table~\ref{tab:rob} repeats the analysis for six specifications. None rejects linearity at 5\%. The point estimate of $c$ ranges from 41\% to 70\%, and the confidence sets are wide and often disconnected. Specification (6) is the closest to the original study: nominal growth and contemporaneous debt, in our parsimonious specification. It gives the weakest evidence of all (bootstrap $p=0.93$; 95\% set $[22.7,\,85.3]$). The earlier 63.1\% estimate was therefore not a robust feature of the data.

\begin{table}[t]
\centering
\begin{threeparttable}
\caption{Robustness of threshold inference}\label{tab:rob}
\scriptsize
\setlength{\tabcolsep}{2.5pt}\begin{tabular}{lcccccccc}
\toprule
 & \multicolumn{2}{c}{LM3 $p$} & \multicolumn{4}{c}{Hansen threshold model} & \multicolumn{2}{c}{LSTR} \\
\cmidrule(lr){2-3}\cmidrule(lr){4-7}\cmidrule(lr){8-9}
Specification & restr. & full & sup-$F$ & boot.\ $p$ & $\hat c$ & 95\% LR confidence set & $\hat c$ & boot.\ $p$ \\
\midrule
(1) Baseline & 0.155 & 0.326 & 11.20 & 0.394 & 49.3 & [33.9, 50.5] $\cup$ [67.4, 72.0]$^a$ & 49.6 & 0.409 \\
(2) + debt service$_{t-1}$ & 0.067 & 0.387 & 10.94 & 0.440 & 49.3 & [33.9, 50.5] $\cup$ [67.4, 78.2]$^a$ & 41.0 & 0.287 \\
(3) + 1994, 2020 dummies & 0.230 & 0.466 & 10.97 & 0.470 & 67.4 & [33.9, 39.9] $\cup$ [49.3, 50.5] $\cup$ [67.4, 70.9]$^a$ & 70.3 & 0.503 \\
(4) WDI openness & 0.095 & 0.128 & 12.79 & 0.295 & 49.3 & [33.9, 44.0] $\cup$ [47.8, 50.5] $\cup$ \{67.4, 72.0\} & 49.6 & 0.305 \\
(5) Nominal growth, $d_{t-1}$ & 0.201 & 0.406 & 15.33 & 0.370 & 64.9 & \{50.3, 51.9\} $\cup$ [60.2, 72.0] & 65.1 & 0.431 \\
(6) Nominal growth, $d_t$ & 0.688 & 0.972 & 4.09 & 0.928 & 47.2 & [22.7, 85.3] & 46.7 & 0.966 \\
\bottomrule
\end{tabular}
\begin{tablenotes}\footnotesize
\item $^a$ The set also contains the isolated point 31.6. ``restr.'': only the intercept and debt switch; ``full'': all regressors switch. Hansen sup-$F$: 1{,}999 fixed-regressor bootstrap replications; LSTR: bootstrap LR test with 499 wild replications, re-estimating $(\gamma,c)$ in each. Debt enters with a lag in (1)--(5) and contemporaneously in (6); the original nominal growth series is the dependent variable in (5)--(6).
\end{tablenotes}
\end{threeparttable}
\end{table}

The econometric verdict is clear. With 44 annual observations, Senegal's data are compatible with no threshold at all, or with a threshold almost anywhere between one third and three quarters of GDP. A debt ceiling must therefore rest on a different foundation. We turn to an explicit decision problem, in which the growth--debt estimates, with their uncertainty, enter as one input among others.

\section{A stochastic control model of the optimal debt ceiling}\label{sec:model}
\subsection{Debt dynamics}
Let $D_t$ be public debt, $Y_t$ nominal GDP, $i$ the effective nominal interest rate and $S_t$ the primary surplus. The budget identity $\mathrm dD_t=(iD_t-S_t)\,\mathrm dt$ implies, for the ratio $X_t=D_t/Y_t$,
\begin{equation}\label{eq:det}
\mathrm dX_t=\big[(r-g)X_t - s_t\big]\,\mathrm dt ,
\end{equation}
where $r$ and $g$ are the real interest and growth rates and $s_t=S_t/Y_t$. In discrete time, $X_t-X_{t-1}=\frac{r-g}{1+g}X_{t-1}-s_t$. Two consequences correct the theoretical section of the earlier version. First, the stock of debt increases by $D_t-D_{t-1}$. Second, the debt ratio grows autonomously only when $r>g$, so borrowing is favourable to the dynamics when growth exceeds the interest rate, not the reverse.

We split the primary balance into a structural component $-p$ (a primary deficit $p\ge0$) and a discretionary consolidation effort. We add uncertainty: shocks to growth, the exchange rate (much of Senegal's debt is in foreign currency; the 1994 devaluation raised the ratio by 44 log points in one year), interest rates, and below-the-line operations or data revisions. Let $(\Omega,\mathcal F,(\mathcal F_t),\mathbb P)$ carry a standard Brownian motion $W$. The controlled debt ratio is
\begin{equation}\label{eq:sde}
\mathrm dX_t=\big[\mu(X_t)X_t+p\big]\,\mathrm dt+\sigma X_t\,\mathrm dW_t-\mathrm d\xi_t,\qquad X_{0-}=x>0,
\end{equation}
where $\mu(x)=r(x)-g(x)$ is the (possibly state-dependent) interest--growth differential. The econometric growth--debt relation of Section~\ref{sec:econ} enters through $g(x)$. The control $\xi$ is the cumulative discretionary reduction of the debt ratio (primary surpluses beyond $-p$, privatisation receipts, etc.). It belongs to the admissible set $\mathcal A$ of non-decreasing, right-continuous, $(\mathcal F_t)$-adapted processes with $\xi_{0-}=0$ such that $X_t\ge0$. Consolidation can be gradual ($\mathrm d\xi_t=u_t\,\mathrm dt$) or lumpy (jumps of $\xi$).

\subsection{Objective}
The government minimises
\begin{equation}\label{eq:J}
J(x;\xi)=\E_x\!\left[\int_0^\infty e^{-\rho t}h(X_t)\,\mathrm dt+\kappa\int_{[0,\infty)}e^{-\rho t}\,\mathrm d\xi_t\right],\qquad V(x)=\inf_{\xi\in\mathcal A}J(x;\xi).
\end{equation}
The flow cost of carrying debt, $h$, is increasing and convex. We use
\begin{equation}\label{eq:h}
h(x)=\theta x^2,\qquad \theta=(1+\lambda)\,\phi .
\end{equation}
Here $\phi$ is the sensitivity of the sovereign risk premium to the debt ratio, so the premium $\phi x$ applied to the whole stock costs $\phi x^2$ per year. The factor $1+\lambda$ reflects the excess burden $\lambda$ of the distortionary taxes that finance it. The base interest rate is not counted in $h$: it already drives the debt dynamics through $\mu$. The marginal cost of consolidation $\kappa$ measures the welfare cost of retiring one unit of debt ratio:
\begin{equation}\label{eq:kappa}
\kappa=\lambda+m ,
\end{equation}
where $m$ is the fiscal multiplier (output lost per unit of consolidation) and $\lambda$ the excess burden of the taxes raised. The quadratic form has a tax-smoothing interpretation \citep{Barro1979} and follows \citet{CadenillasHuaman2016}. Only the ratio $\kappa/\theta$ matters for the ceiling.

\subsection{HJB variational inequality and the free boundary}
Let $\mathcal L f(x)=\tfrac12\sigma^2x^2f''(x)+[\mu(x)x+p]f'(x)$. The dynamic programming principle yields the variational inequality
\begin{equation}\label{eq:vi}
\min\Big\{\,h(x)+\mathcal L V(x)-\rho V(x)\ ,\ \kappa-V'(x)\,\Big\}=0,\qquad x>0 .
\end{equation}
In the inaction region $\{V'<\kappa\}$, it is optimal not to intervene and $V$ solves the linear ODE $(\mathcal L-\rho)V+h=0$. In the action region $\{V'=\kappa\}$, it is optimal to reduce debt at unit cost $\kappa$. Because $h$ is convex and increasing, the inaction region is an interval $(0,b^*)$. The \emph{optimal debt ceiling} $b^*$ is the free boundary, determined by the smooth-fit (super-contact) conditions
\begin{equation}\label{eq:smooth}
V'(b^*)=\kappa,\qquad V''(b^*)=0 .
\end{equation}
The optimal policy keeps $X$ in $[0,b^*]$ with minimal effort. If $x>b^*$, it makes an immediate reduction of $x-b^*$. Thereafter it reflects $X$ at $b^*$ (a Skorokhod reflection), i.e.\ $\xi^*$ increases only when $X^*_t=b^*$ \citep{HarrisonTaksar1983,KaratzasShreve1984}.

\begin{proposition}[Explicit ceiling]\label{prop:1}
Let $\mu(x)\equiv\mu$, $p=0$, $h(x)=\theta x^2$ and $K:=\rho-2\mu-\sigma^2>0$. Let $m_1$ be the positive root of $\tfrac12\sigma^2m(m-1)+\mu m-\rho=0$; then $m_1>2$. The optimal debt ceiling is
\begin{equation}\label{eq:bstar}
b^*=\frac{\kappa}{\theta}\cdot\frac{K\,(m_1-1)}{2\,(m_1-2)} ,
\end{equation}
and the value function is
\begin{equation}\label{eq:V}
V(x)=\begin{cases}\dfrac{\theta}{K}x^2+A\,x^{m_1}, & 0\le x\le b^*,\\[2mm] V(b^*)+\kappa\,(x-b^*), & x>b^*,\end{cases}\qquad A=-\frac{2\theta\,(b^*)^{2-m_1}}{K\,m_1(m_1-1)}<0 .
\end{equation}
The reflected policy $\xi^*$ at $b^*$ is optimal.
\end{proposition}

\begin{proof}[Proof]
On $(0,b^*)$ the ODE $\tfrac12\sigma^2x^2V''+\mu xV'-\rho V+\theta x^2=0$ has particular solution $\theta x^2/K$ and homogeneous solutions $x^{m_1},x^{m_2}$ with $m_2<0<m_1$.\\ Boundedness near $0$ excludes $x^{m_2}$. Since the quadratic in $m$ equals $-K<0$ at $m=2$, we have $m_1>2$. Imposing \eqref{eq:smooth} gives $A\,m_1 b^{m_1-1}=-2\theta b/[K(m_1-1)]$ and $2\theta b(m_1-2)/[K(m_1-1)]=\kappa$, i.e.\ \eqref{eq:bstar}.\\ \emph{Verification.} (i) On $(0,b^*)$, $V''=2\theta/K+Am_1(m_1-1)x^{m_1-2}\ge0$ with equality only at $b^*$, so $V'$ increases to $\kappa$ and $V'\le\kappa$. (ii) On $(b^*,\infty)$, let $\varphi(x)=\theta x^2+\mu x\kappa-\rho[V(b^*)+\kappa(x-b^*)]$. \\
Then $\varphi(b^*)=-\tfrac12\sigma^2b^{*2}V''(b^*)=0$. Differentiating the ODE at $b^*$ gives $\varphi'(b^*)=-\tfrac12\sigma^2b^{*2}V'''(b^*)>0$, because $V'''=A m_1(m_1-1)(m_1-2)x^{m_1-3}<0$.\\ 
As $\varphi$ is convex, $\varphi\ge0$, so $(\mathcal L-\rho)V+h\ge0$. Hence $V$ is a $C^2$ solution of \eqref{eq:vi}. Applying the Meyer--It\^o formula to $e^{-\rho t}V(X_t)$ for any $\xi\in\mathcal A$ and using $V'\le\kappa$ gives $V(x)\le J(x;\xi)$. \\
Equality holds for $\xi^*$, since $\mathrm d\xi^*$ charges only $\{X=b^*\}$, where $V'=\kappa$, and $(\mathcal L-\rho)V+h=0$ on $[0,b^*)$. \\
The condition $K>0$ ensures $\E[X^2_t]e^{-\rho t}\to0$ under any policy with finite cost (transversality). See \citet{CadenillasHuaman2016} and \citet{Ferrari2018} for complete arguments in closely related settings.
\end{proof}

\begin{remark}
The ceiling \eqref{eq:bstar} is linear in the cost ratio $\kappa/\theta$. Consolidation that is more costly (a larger multiplier) postpones action, and debt that is more costly to carry (steeper risk premia) lowers the ceiling. When $K\le0$ the explicit formula no longer applies, but the controlled process is bounded by the ceiling and the problem remains well posed; we then solve \eqref{eq:vi} numerically.
\end{remark}

\subsection{Gradual consolidation}
An immediate reduction of $x-b^*$ is a mathematical idealisation. Fiscal adjustment is spread over time. We therefore also solve the problem with $\mathrm d\xi_t=u_t\,\mathrm dt$ and $u_t\in[0,\bar u]$, where $\bar u$ is the maximum feasible consolidation per year:
\begin{equation}\label{eq:hjbu}
\min_{u\in[0,\bar u]}\Big\{h(x)+\kappa u+\tfrac12\sigma^2x^2V''+[\mu(x)x+p-u]V'-\rho V\Big\}=0 .
\end{equation}
The optimal control is bang-bang: $u^*=\bar u$ when $V'(x)>\kappa$ and $u^*=0$ otherwise. The trigger $\tilde b(\bar u)$ increases to $b^*$ as $\bar u\to\infty$.

\subsection{Numerical method}
For state-dependent drifts, $p>0$ and the bounded-rate problem, we discretise \eqref{eq:vi} and \eqref{eq:hjbu} on $[0,4]$ with 3{,}000 cells. We use an upwind scheme for the drift and central differences for the diffusion, which gives a monotone scheme in the sense of \citet{KushnerDupuis2001}. The discrete variational inequality is solved by Howard's policy iteration \citep{Bokanowski2009}. At each node the policy chooses between the continuation equation and the gradient constraint $V_i-V_{i-1}=\kappa\Delta x$ (or between $u=0$ and $u=\bar u$). Convergence takes fewer than ten iterations. For constant drift, the numerical ceiling matches \eqref{eq:bstar} to within one grid step: 59.2\% versus 59.07\%. The result is insensitive to the upper boundary of the grid.

\section{Calibration and results}\label{sec:results}
\subsection{Calibration}
Table~\ref{tab:calib} lists the baseline parameters, all in real annual terms. Growth is the 1981--2024 mean of real GDP growth. The real effective interest rate of 2.5\% reflects a mix of concessional and market debt. Volatility is the standard deviation of annual log changes in the debt ratio over 1981--2024 (0.158), excluding the 2006 MDRI cancellation, which was a discrete relief event rather than a shock of the diffusion. The spread sensitivity (4 basis points per point of debt) is in the range reported for emerging markets \citep{Baldacci2011}. The multiplier of 0.4 is in line with evidence that spending multipliers in developing countries are well below one \citep{Kraay2014}. The baseline sets the structural primary deficit to zero; $p>0$ is explored in the sensitivity analysis. Section~\ref{sec:estim} confronts these values with BCEAO fiscal data.

\begin{table}[t!]
\centering
\begin{threeparttable}
\caption{Baseline calibration}\label{tab:calib}
\small
\begin{tabular}{llll}
\toprule
Parameter & Symbol & Value & Range explored \\
\midrule
Real GDP growth & $g$ & 3.64\% & MC: $\mathcal N(3.64, 0.39^2)$ \\
Real effective interest rate & $r$ & 2.5\% & 1.5--5.5\% \\
Interest--growth differential & $\mu=r-g$ & $-1.14\%$ & --- \\
Volatility of the debt ratio & $\sigma$ & 0.15 & 0.10--0.20 \\
Social discount rate & $\rho$ & 5\% & 3--8\% \\
Spread sensitivity to debt & $\phi$ & 0.04 & 0.02--0.08 \\
Excess burden of taxation & $\lambda$ & 0.3 & 0.2--0.5 \\
Fiscal multiplier & $m$ & 0.4 & 0.2--1.0 \\
Structural primary deficit & $p$ & 0 & 0--3\% of GDP \\
\midrule
Implied cost of carrying debt & $\theta=(1+\lambda)\phi$ & 0.052 & \\
Implied cost of consolidation & $\kappa=\lambda+m$ & 0.70 & \\
\bottomrule
\end{tabular}
\begin{tablenotes}\footnotesize
\item MC: Monte Carlo distribution used in Section~\ref{sec:mc}; the other parameters are drawn uniformly over the indicated ranges (with $m\in[0.2,0.8]$, $r\in[1.5,4.5]\%$, $\rho\in[3,7]\%$). The standard deviation of $g$ is the standard error of the sample mean.
\end{tablenotes}
\end{threeparttable}
\end{table}

\subsection{The baseline ceiling}
\begin{figure}[h!]
\centering
\includegraphics[width=\textwidth]{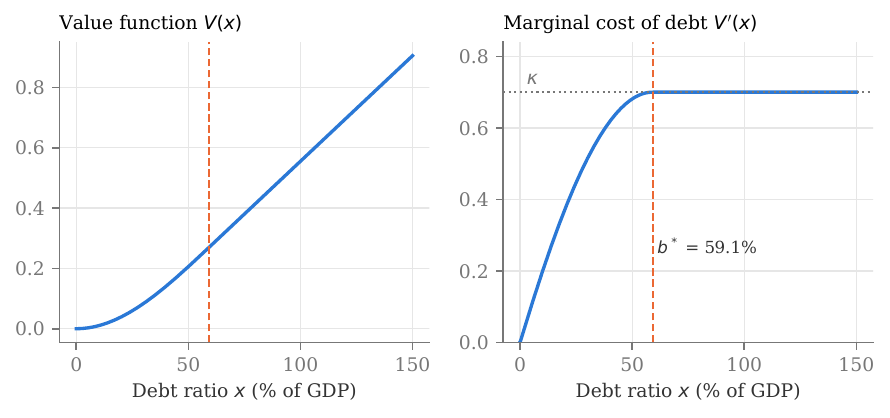}
\caption{Baseline value function $V$ and marginal cost of debt $V'$. The ceiling $b^*$ is the point where $V'$ reaches the consolidation cost $\kappa$ with zero slope (smooth fit).}
\label{fig:value}
\end{figure}

With the baseline calibration, $m_1=3.34$, $K=0.0503$ and \eqref{eq:bstar} gives
\[
b^*=59.1\%\ \text{of GDP}.
\]
Figure~\ref{fig:value} shows the value function and its derivative. The marginal cost of debt $V'(x)$ rises smoothly and reaches the consolidation cost $\kappa$ with zero slope at $b^*$. Below the ceiling, the expected discounted cost of carrying an additional unit of debt is lower than the cost of retiring it. Above the ceiling, it is higher.

\subsection{Comparative statics}
\begin{figure}[h!]
\centering
\begin{minipage}{0.49\textwidth}\centering
\includegraphics[width=\textwidth]{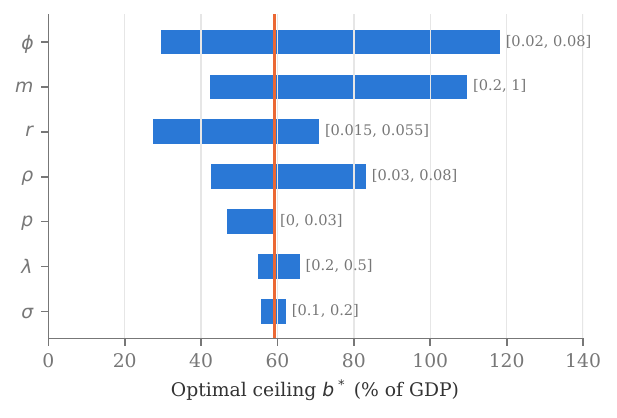}
\caption{One-at-a-time sensitivity of $b^*$ over the ranges in brackets (vertical line: baseline).}\label{fig:tornado}
\end{minipage}\hfill
\begin{minipage}{0.49\textwidth}\centering
\includegraphics[width=\textwidth]{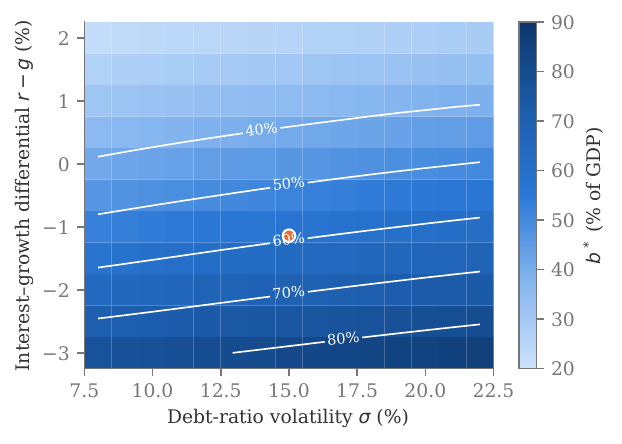}
\caption{Optimal ceiling as a function of $\sigma$ and $r-g$ (dot: baseline).}\label{fig:heat}
\end{minipage}
\end{figure}

Figures~\ref{fig:tornado} and \ref{fig:heat} and Table~\ref{tab:sens} report the sensitivity of $b^*$. The ceiling is most sensitive to $\phi$ and $m$, i.e.\ to the relative cost of carrying versus reducing debt. Halving the spread sensitivity to 2 basis points doubles the ceiling to 118\%; doubling it to 8 basis points halves the ceiling to 30\%. A multiplier of 1 instead of 0.4 raises $b^*$ to 110\%. Higher real interest rates lower the ceiling substantially: moving from concessional-type rates (1.5\%) to market-type rates (5.5\%) cuts $b^*$ from 71\% to 27\%. This is directly relevant for Senegal, whose financing has shifted towards Eurobonds and regional market debt. A structural primary deficit of 1--3\% of GDP lowers $b^*$ to 52--47\%.

Two results are less intuitive. The ceiling \emph{increases} with volatility, from 56\% at $\sigma=0.10$ to 62\% at $\sigma=0.20$. With proportional intervention costs, uncertainty creates an option value of waiting: part of an adverse shock may be reversed by a favourable one, so the inaction region widens. This does not mean that volatility is harmless. The value function, i.e.\ the expected cost, rises with $\sigma$ (at $x=118.4\%$, from 0.672 at $\sigma=0.10$ to 0.697 at $\sigma=0.20$), and so does the average effort needed to defend the ceiling (0.6\% versus 1.4\% of GDP per year over 20 years). The ceiling also increases with the discount rate, because a more impatient government gives more weight to the immediate cost of consolidation than to the future cost of debt.

\begin{table}[t]
\centering
\begin{threeparttable}
\caption{Optimal debt ceiling $b^*$ (\% of GDP) under alternative parameters}\label{tab:sens}
\small
\begin{tabular}{llllll}
\toprule
$\sigma$ & 0.10: 55.6 & 0.125: 57.5 & 0.15: 59.2 & 0.175: 60.8 & 0.20: 62.3 \\
$r$ & 1.5\%: 70.9 & 2.5\%: 59.2 & 3.5\%: 47.9 & 4.5\%: 37.2 & 5.5\%: 27.3 \\
$\rho$ & 3\%: 42.5 & 4\%: 50.9 & 5\%: 59.2 & 6\%: 67.2 & 8\%: 83.2 \\
$\phi$ & 0.02: 118.3 & 0.03: 78.8 & 0.04: 59.2 & 0.06: 39.5 & 0.08: 29.6 \\
$\lambda$ & 0.2: 54.9 & 0.3: 59.2 & 0.4: 62.8 & 0.5: 65.9 & \\
$m$ & 0.2: 42.3 & 0.4: 59.2 & 0.6: 76.0 & 0.8: 92.9 & 1.0: 109.7 \\
$p$ & 0: 59.2 & 1\%: 51.9 & 2\%: 48.5 & 3\%: 46.7 & \\
\bottomrule
\end{tabular}
\begin{tablenotes}\footnotesize
\item Numerical solution of \eqref{eq:vi}; other parameters at baseline. Grid step 0.13 points of GDP.
\end{tablenotes}
\end{threeparttable}
\end{table}

\subsection{Feeding the econometric estimates into the ceiling}
The growth--debt estimates enter the model through the drift, $\mu(x)=r-g-\Gamma(x)$, where $\Gamma(x)$ is the estimated debt effect on growth, centred on its sample mean. With the linear estimate ($\hat\beta_d=0.003$), $b^*=59.9\%$, essentially the baseline. At the lower and upper ends of its 95\% interval ($-0.021$ and $0.027$), $b^*=55.6\%$ and $69.3\%$. If one takes the LSTR estimate at face value, the growth drop above $\hat c$ accelerates debt accumulation, and the ceiling locks onto the estimated threshold ($b^*=49.6\%$). Re-solving the control problem for each of 299 wild bootstrap draws of the LSTR model gives a median of 49.4\% and a 90\% interval of $[41.2,\,69.6]\%$. Thus, even under the econometric model most favourable to a threshold, the implied optimal ceiling lies below 70\%.

\subsection{Parameter uncertainty}\label{sec:mc}
\begin{figure}[h!]
\centering
\includegraphics[width=0.62\textwidth]{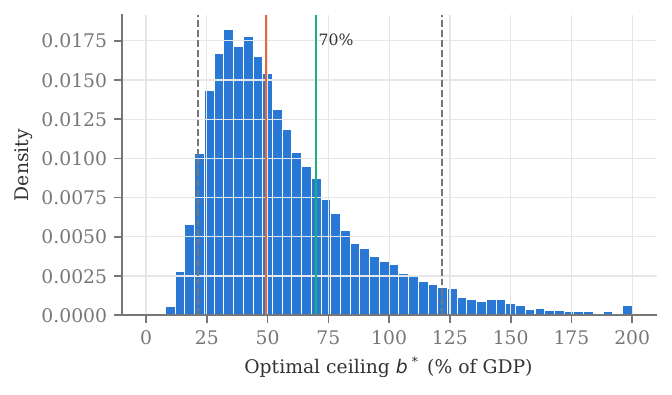}
\caption{Distribution of the optimal ceiling under parameter uncertainty (20{,}000 draws). Solid orange line: median (49\%); dashed lines: 5th and 95th percentiles; green line: WAEMU norm.}
\label{fig:mc}
\end{figure}

We draw 20{,}000 parameter vectors from the distributions in Table~\ref{tab:calib} and compute $b^*$ for each draw, using \eqref{eq:bstar} when $K>0$ and the numerical solution otherwise (4.9\% of draws). Figure~\ref{fig:mc} shows the distribution: median 49.2\%, interquartile range 34.7--71.4\%, and 90\% interval 21.5--121.7\%. The probability that the optimal ceiling is below the WAEMU norm is 0.74, and the probability that it is below Senegal's 2024 debt ratio is 0.94. Spearman rank correlations identify the drivers: $\phi$ ($-0.71$), $\rho$ ($+0.35$), $r$ ($-0.36$), $m$ ($+0.39$) and $g$ ($+0.17$). Volatility and the excess burden matter little ($+0.06$ and $+0.08$).

\subsection{Adjustment from the 2024 level}
Senegal starts far above any plausible ceiling. With unbounded intervention, the optimal policy prescribes an immediate reduction from 118.4\% to 59\%. Once at the ceiling, defending it against shocks requires discretionary effort of 1.2\% of GDP per year on average over the following 16 years when $p=0$. The effort is front-loaded: it is highest in the first years, when all paths start at the ceiling. The average effort is 1.5\% with $p=1\%$ (ceiling 52\%) and 2.1\% with $p=2\%$ (ceiling 48.5\%). Without any discretionary consolidation, the probability that debt is still above 70\% after 5, 10 and 15 years is 0.89, 0.74 and 0.63 (baseline, $p=0$). The favourable $r-g$ alone will not bring debt back to the norm within a reasonable horizon.

\begin{figure}[h!]
\centering
\includegraphics[width=0.85\textwidth]{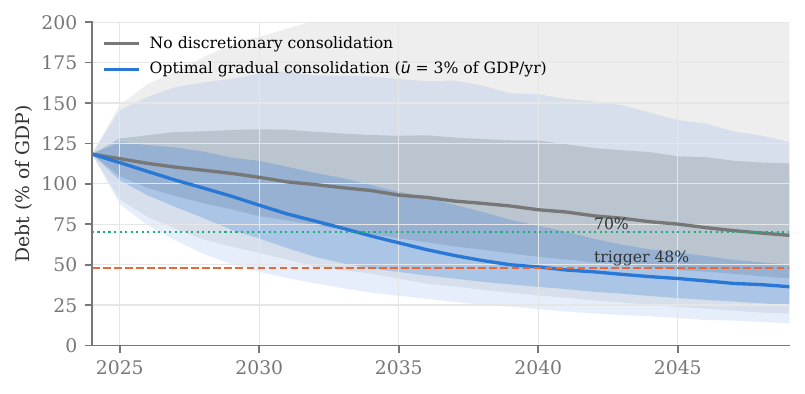}
\caption{Simulated debt paths from 118.4\% of GDP in 2024: no discretionary consolidation (grey) versus optimal gradual consolidation with $\bar u=3\%$ of GDP per year (blue). Lines: medians; shaded areas: 50\% and 90\% bands.}
\label{fig:paths}
\end{figure}

The bounded-rate problem \eqref{eq:hjbu} is more realistic. Table~\ref{tab:bounded} and Figure~\ref{fig:paths} report the optimal trigger and simulated paths (5{,}000 paths, weekly steps). With $\bar u=3\%$ of GDP per year, the government should consolidate at full speed whenever debt exceeds 48\%. The median time to bring debt below 70\% is 6.8 years, the probability of doing so within ten years is 0.63, and median debt after ten years is 68\%. Because the ability to adjust is limited, the trigger is lower than the unbounded ceiling: the government must start earlier when it cannot act forcefully.

\begin{table}[t]
\centering
\begin{threeparttable}
\caption{Gradual consolidation: optimal trigger and adjustment from 118.4\% of GDP}\label{tab:bounded}
\small
\begin{tabular}{lcccccc}
\toprule
Maximum effort $\bar u$ (\% of GDP per year) & 1 & 2 & 3 & 5 & 10 & $\infty$ \\
\midrule
Optimal trigger $\tilde b(\bar u)$ (\% of GDP) & 41.2 & 45.3 & 48.1 & 51.7 & 55.2 & 59.1 \\
Median years to fall below 70\% & --- & 7.3 & 6.8 & 5.7 & --- & 0 \\
$\Pr$(below 70\% within 10 years) & --- & 0.57 & 0.63 & 0.77 & --- & 1 \\
\bottomrule
\end{tabular}
\begin{tablenotes}\footnotesize
\item Baseline calibration, $p=0$. Adjustment statistics from 5{,}000 simulated paths; ``---'': not simulated.
\end{tablenotes}
\end{threeparttable}
\end{table}

\section{Estimating the cost of debt from fiscal data}\label{sec:estim}
The ceiling depends on the cost ratio $\kappa/\theta$ (Proposition~\ref{prop:1}), and it is linear in that ratio. Up to this point the ratio has been calibrated. This section uses the BCEAO government financial operations tables (TOFE, 1980--2024) to estimate it, in two ways. The first measures the cost of carrying debt directly from the interest bill. The second recovers the cost ratio from the government's past fiscal behaviour.

\subsection{Data}
The TOFE series are interest on public debt (total, domestic and external) and three primary balances: the current, the basic (\emph{solde primaire de base}) and the balance excluding grants. All are in billions of CFA francs; we scale them by nominal GDP. The tables need care.
\begin{enumerate}
\item The domestic/external split of interest is consistent up to 2015 but not afterwards: from 2016, the two components add up to more than the total. Only total interest is used after 2015.
\item The current primary balance and the balance excluding grants are missing for 2002--2015. Moreover, the latter reaches $-16\%$ to $-21\%$ of GDP in 2019--2023, values that should be checked with the BCEAO. The basic primary balance is the only complete series, so we use it. It excludes externally financed investment and is the WAEMU's own surveillance concept.
\item The basic primary balance falls by about 9 points of GDP in 2019, in line with the revised fiscal data published after the audit of public finances. We treat 2019--2024 as a separate level (dummy variable) and check every result on the 1981--2018 sample.
\end{enumerate}

\subsection{Direct route: the interest bill}
\begin{figure}[h!]
\centering
\includegraphics[width=\textwidth]{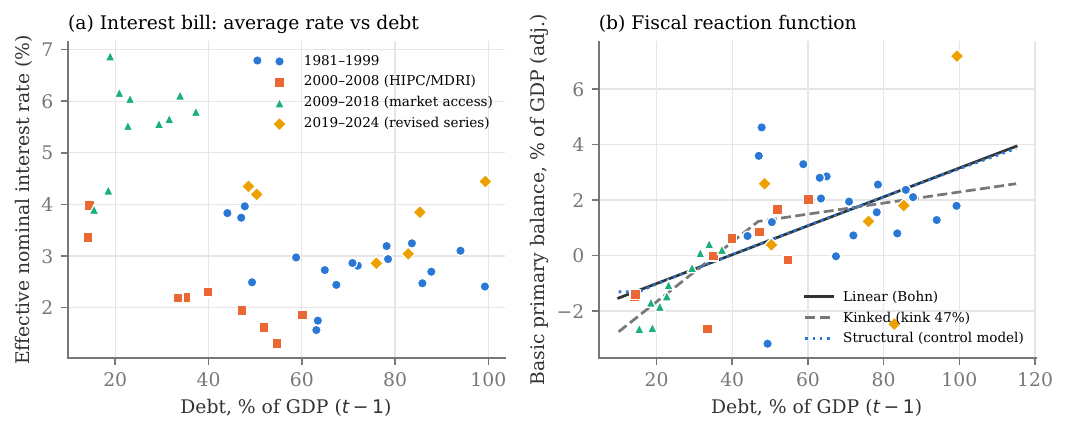}
\caption{Fiscal data and the cost of debt. (a) Effective nominal interest rate against lagged debt: the average rate is driven by financing regimes, not by debt. (b) Basic primary balance (net of the 2019 revision and output-gap effects) against lagged debt, with the linear, kinked and structural fitted reaction functions.}
\label{fig:fiscal}
\end{figure}

If the risk premium rises with debt, so that $\phi>0$, the effective interest rate $i_t=\text{interest}_t/D_{t-1}$ should increase with the debt ratio. Table~\ref{tab:route1} and Figure~\ref{fig:fiscal}(a) show the opposite. The effective nominal rate is \emph{negatively} related to lagged debt: $-0.028$ unconditionally, and $-0.015$ (s.e.\ 0.005) once we control for the debt-relief years (HIPC/MDRI), the market-access period (2009 onwards) and the revised series. In real terms, and on 1981--2015 with the external share of interest as a control, the coefficient is zero. Regime variables explain the effective rate: the market-access period raises it by about 2 points, debt relief lowers it by 1.5 points, and a higher share of external (largely concessional) interest lowers it.

The result reflects a measurement problem, not a property of Senegal's debt. The effective rate is an \emph{average} over a stock of debt contracted at different dates, maturities and degrees of concessionality. The risk premium in \eqref{eq:h} applies to the \emph{marginal} unit of borrowing. In 2019--2024 the average rate even fell while debt rose, because the revised debt stock grew faster than the interest bill. The interest bill therefore cannot identify $\phi$. Estimating it requires market prices: Eurobond spreads since 2011, regional bond yields, or a panel of frontier issuers. In what follows, $\phi$ remains calibrated.

\begin{table}[t]
\centering
\begin{threeparttable}
\caption{Effective interest rate and debt (direct route)}\label{tab:route1}
\footnotesize\setlength{\tabcolsep}{3pt}
\begin{tabular}{lccccc}
\toprule
 & (1) & (2) & (3) & (4) & (5) \\
Dependent variable & $i_t$ & $i_t$ & $i_t$ & $i_t-\pi_t$ & $i_t$ \\
\midrule
$d_{t-1}$ & $-0.028$ (0.011) & $-0.015$ (0.005) & $-0.014$ (0.006) & $-0.000$ (0.037) & 0.001 (0.013) \\
$i_{t-1}$ & & & 0.330 (0.132) & & \\
Market access (2009+) & & 1.927 (0.471) & 1.127 (0.491) & 5.799 (2.123) & \\
HIPC/MDRI (2000--06) & & $-1.452$ (0.332) & $-1.082$ (0.340) & 0.583 (1.799) & \\
Revised series (2019+) & & $-1.101$ (0.371) & $-0.649$ (0.421) & $-3.589$ (2.016) & \\
External share of interest & & & & & $-6.346$ (1.890) \\
\midrule
Sample & 1981--2024 & 1981--2024 & 1982--2024 & 1981--2024 & 1981--2015 \\
$R^2$ & 0.219 & 0.694 & 0.738 & 0.656 & 0.416 \\
\bottomrule
\end{tabular}
\begin{tablenotes}\footnotesize
\item $i_t$: interest on public debt (TOFE) over the debt stock at end $t-1$, in \%. $\pi_t$: GDP deflator inflation. Column (4) also includes a 1994 devaluation dummy. HAC standard errors (2 lags) in parentheses. A positive coefficient on $d_{t-1}$ would indicate a debt-elastic risk premium ($\phi>0$).
\end{tablenotes}
\end{threeparttable}
\end{table}

\subsection{Revealed preference: the fiscal reaction function}
The control model also predicts how the primary balance should respond to debt. Inverting that prediction recovers the cost parameters from observed behaviour, as in structural estimation of dynamic decision models. To obtain a smooth policy that can be confronted with annual data, we let consolidation have a quadratic cost.

\begin{proposition}[Revealed cost ratio]\label{prop:2}
Let $\mu(x)\equiv\mu$ and $h(x)=\theta x^2$. Let the discretionary primary balance $u\in\mathbb R$ enter \eqref{eq:sde} as $\mathrm d\xi_t=u_t\,\mathrm dt$ and cost $\tfrac12\kappa_2u_t^2$ per unit of time. Then $V(x)=ax^2+bx+c$, and the optimal policy is the linear fiscal reaction function $u^*(x)=V'(x)/\kappa_2=\beta x+\beta_0$, with
\begin{equation}\label{eq:revealed}
\frac{\theta}{\kappa_2}=\frac{\beta\,(\beta+K)}{2},\qquad K=\rho-2\mu-\sigma^2 .
\end{equation}
\end{proposition}
\begin{proof}
Substituting $V=ax^2+bx+c$ and $u^*=V'/\kappa_2$ into the HJB equation $\rho V=\theta x^2+[\mu x+p]V'+\tfrac12\sigma^2x^2V''-V'^2/(2\kappa_2)$ and matching the $x^2$ terms gives $\theta=aK+2a^2/\kappa_2$. With $\beta=2a/\kappa_2$, this is \eqref{eq:revealed}. The positive root for $a$ gives the minimal cost. We also checked \eqref{eq:revealed} against the numerical solver.
\end{proof}

The slope $\beta$ is the coefficient of the classic fiscal reaction function \citep{Bohn1998,MendozaOstry2008}. Proposition~\ref{prop:2} turns it into a revealed cost ratio. Table~\ref{tab:route2} estimates it with the basic primary balance, the output gap (HP filter, $\lambda=100$) and the revision dummy. The response is positive, significant and stable across samples. The primary balance improves by 0.052 points of GDP for each additional point of debt (s.e.\ 0.011), and by 0.061--0.067 in the long run in the dynamic specification. Equation \eqref{eq:revealed} then gives $\theta/\kappa_2=0.0027$ (s.e.\ 0.0009) in the static specification and 0.0034--0.0039 in the dynamic ones.

\emph{Reconciliation with the calibration.} With quadratic costs, the marginal cost of a consolidation of size $u$ is $\kappa_2u$. The calibrated pair ($\theta=0.052$, $\kappa=0.70$) is consistent with the revealed ratio if $\kappa_2\bar u=\kappa$, which gives a typical effort of $\bar u=\kappa\,(\theta/\kappa_2)/\theta\approx3.6\%$ of GDP per year. This is the order of magnitude of the adjustment cap used in Table~\ref{tab:bounded}. Past fiscal behaviour is therefore not inconsistent with the baseline calibration. It does not, however, pin down the linear cost $\kappa$ by itself.

\begin{table}[t]
\centering
\begin{threeparttable}
\caption{Fiscal reaction function and revealed cost of debt}\label{tab:route2}
\footnotesize\setlength{\tabcolsep}{3pt}
\begin{tabular}{lcccc}
\toprule
 & \multicolumn{2}{c}{1981--2024} & \multicolumn{2}{c}{1981--2018} \\
\cmidrule(lr){2-3}\cmidrule(lr){4-5}
 & Static & Dynamic & Static & Dynamic \\
\midrule
\multicolumn{5}{l}{\emph{A. Linear reaction function (dependent: basic primary balance, \% of GDP)}}\\
$d_{t-1}$ & 0.052 (0.011) & 0.041 (0.010) & 0.053 (0.011) & 0.027 (0.008) \\
$pb_{t-1}$ & & 0.387 (0.080) & & 0.553 (0.102) \\
Output gap & 0.047 (0.096) & $-0.013$ (0.062) & $-0.005$ (0.090) & $-0.001$ (0.070) \\
Revised series (2019+) & $-8.865$ (1.038) & $-5.863$ (0.924) & & \\
Long-run response $\beta$ & 0.052 (0.011) & 0.067 (0.014) & 0.053 (0.011) & 0.061 (0.013) \\
$R^2$ & 0.750 & 0.833 & 0.434 & 0.713 \\
Revealed $\theta/\kappa_2$, eq.\ \eqref{eq:revealed} & 0.0027 (0.0009) & 0.0039 (0.0012) & 0.0027 (0.0009) & 0.0034 (0.0011) \\
\midrule
\multicolumn{5}{l}{\emph{B. Kinked reaction function $pb_t=\dots+\beta_1d_{t-1}+\beta_2(d_{t-1}-\tau)^+$}}\\
Kink $\hat\tau$ (\% of GDP) & 46.8 & & 47.0 & \\
Slope below kink $\beta_1$ & 0.108 (0.027) & & 0.116 (0.028) & \\
Slope above kink $\beta_1+\beta_2$ & 0.020 & & 0.009 & \\
Bootstrap sup-$F$ test of no kink & $p=0.25$ & & $p=0.016$ & \\
Bootstrap 90\% interval for $\tau$ & [33.1, 85.7] & & [33.5, 67.5] & \\
\midrule
\multicolumn{5}{l}{\emph{C. Structural estimation (linear + quadratic consolidation cost)}}\\
Revealed $\theta/\kappa_1$ & 0.199 [0.077, 0.215] & & 0.199 [0.089, 0.530] & \\
Revealed intervention threshold & 15.4 [13.7, 40.8] & & 15.3 [5.6, 34.5] & \\
Implied ceiling $b^*$ (\% of GDP) & 22.1 [20.4, 57.2] & & 22.1 [8.3, 49.5] & \\
\bottomrule
\end{tabular}
\begin{tablenotes}\footnotesize
\item HAC standard errors (2 lags) in parentheses; for long-run responses and $\theta/\kappa_2$ they are obtained by the delta method. $K=0.0503$ (baseline). Panel B: Hansen-type kink regression estimated over a grid of $\tau$; 1{,}999 (test) and 999 (interval) wild bootstrap replications. Panel C: nonlinear least squares of $pb_t$ on the model policy $u^*(d_{t-1};\theta/\kappa_1,\kappa_2/\kappa_1)$ plus a constant and controls; 90\% wild bootstrap intervals (199 replications) in brackets. The implied ceiling is \eqref{eq:bstar} evaluated at the revealed $\theta/\kappa_1$.
\end{tablenotes}
\end{threeparttable}
\end{table}

\paragraph{Structural estimation of the full model.} To return to the ceiling framework, we combine a linear cost $\kappa_1$ (which creates an inaction region) with a quadratic cost $\kappa_2$ (which makes adjustment gradual). The optimal policy is then $u^*(x)=\max\{0,(V'(x)-\kappa_1)/\kappa_2\}$. Consolidation starts at the debt level where $V'=\kappa_1$ and grows with debt above it. We estimate $(\theta/\kappa_1,\kappa_2/\kappa_1)$ by nonlinear least squares, solving the HJB equation by policy iteration at each evaluation (Table~\ref{tab:route2}, Panel C).

The fitted policy is almost indistinguishable from the linear Bohn rule: the sum of squared residuals is 122.3, against 122.7. The estimated intervention threshold sits at the bottom of the observed range of debt, about 15\% of GDP. In other words, the Senegalese government has responded to debt across the whole range of observed debt levels, so the data contain no inaction region from which $\kappa_1$ could be separated from $\kappa_2$. Taken at face value, the revealed ratio $\theta/\kappa_1=0.20$ is about 2.7 times the calibrated $0.052/0.70=0.074$, and the implied ceiling is 22\% of GDP. The bootstrap interval of 20--57\% (8--50\% on 1981--2018) shows how weakly the linear cost is identified. Its upper end lies close to the baseline ceiling of 59\%.

\paragraph{Fiscal fatigue.} Panel B shows that the response is not uniform. Below about 47\% of GDP, the primary balance rises by 0.11 points per point of debt. Above that level the response almost disappears (0.01--0.02). The kink is significant on 1981--2018 ($p=0.016$), but not once the revised 2019--2024 data are included ($p=0.25$). This pattern of weakening response at high debt is the ``fiscal fatigue'' documented by \citet{Ghosh2013}. It is the opposite of what the control model prescribes. Senegal's past fiscal effort weakened in exactly the region where an optimal ceiling policy requires it to intensify.

\subsection{Implications}
Three conclusions follow. First, the debt-elasticity of borrowing costs cannot be estimated from the interest bill. It needs market spreads, and until then the calibration of $\phi$ is unavoidable. Second, the fiscal reaction function identifies a cost ratio, $\theta/\kappa_2$, that is compatible with the baseline calibration for a typical adjustment effort of about 3.6\% of GDP per year. Read through the full model, it points to a ceiling at or below the baseline (22\%, with a 90\% interval of 20--57\%). The baseline value of 59\% is thus, if anything, not conservative. Third, these are \emph{revealed} preferences. They rest on the assumption that past policy was optimal, and they partly reflect the preferences of official creditors during the adjustment programmes of the 1980s and 1990s. The fiscal-fatigue evidence suggests that the assumption fails at high debt. The normative ceiling of Section~\ref{sec:results} and the revealed one should therefore be read together: the first says where debt should be capped, and the second shows that past behaviour has not delivered that cap.

\section{Conclusion and policy implications}\label{sec:concl}
This paper revisited the question of an optimal debt threshold for Senegal. The econometric evidence, analysed with inference that is valid when the threshold is estimated, does not identify a debt level beyond which growth declines. The estimates are compatible with no threshold, or with one anywhere between about one third and three quarters of GDP. The previously reported 63.1\% threshold is not robust. It arose from nominal growth data containing outliers, contemporaneous debt and conditional inference on an unidentified threshold.

We therefore reformulated the question as a problem of optimal public debt management under uncertainty. The government weighs the convex cost of carrying debt against the cost of consolidating, and the solution is a debt ceiling with an explicit formula in the baseline case. Four policy messages emerge.

\begin{enumerate}
\item \emph{A range, not a number.} Under reasonable calibrations for Senegal, the optimal ceiling is around 50--60\% of GDP, with substantial uncertainty (90\% band 21--122\%). The WAEMU norm of 70\% lies in the upper part of this distribution and should be treated as an upper bound rather than a target.
\item \emph{Financing conditions matter more than growth effects.} The ceiling is most sensitive to the real interest rate and to how strongly risk premia respond to debt. The shift from concessional to market financing lowers Senegal's optimal ceiling markedly. Debt management strategies that lengthen maturities and preserve concessional access therefore raise the country's safe debt level.
\item \emph{An adjustment rule.} From 118\% of GDP, the optimal policy under a realistic cap on annual adjustment is to consolidate at the maximum feasible pace as long as debt exceeds the trigger (about 48\% with a 3\% cap). Even so, bringing debt below 70\% takes about seven years in the median scenario. Relying on a favourable interest--growth differential alone leaves a 74\% probability of still exceeding 70\% after ten years.
\item \emph{Behaviour must change at high debt.} Senegal's primary balance has responded to debt (0.05 points per point of debt), but the response almost vanished above about 47\% of GDP. A credible ceiling therefore needs a fiscal rule that strengthens adjustment as debt rises, which is the opposite of the historical pattern.
\end{enumerate}

The analysis has limitations that point to extensions. The debt-elasticity of borrowing costs could not be estimated from the interest bill and remains calibrated. The revealed-preference estimates identify only a cost ratio and assume that past policy was optimal. Growth effects enter only through the drift, not as a direct welfare cost. The volatility parameter treats rare large shocks (devaluation, hidden-debt revelations) as diffusive. Natural next steps are a jump-diffusion version of \eqref{eq:sde}, regime-switching growth as in \citet{FerrariRodosthenous2020}, partial observation of growth \citep{Callegaro2020}, and a panel extension to WAEMU countries, which would give the growth--debt relation the statistical power a single country cannot provide.

\end{document}